\documentclass[12pt,reqno]{amsart}
\usepackage[T1]{fontenc}
\usepackage{lmodern,amsmath,amssymb,needspace}
\usepackage[margin=1.15in]{geometry}
\usepackage[hidelinks]{hyperref}
\newtheorem{theorem}{Theorem}[section]
\newtheorem{lemma}[theorem]{Lemma}
\newtheorem{proposition}[theorem]{Proposition}
\theoremstyle{remark}
\newtheorem{remark}[theorem]{Remark}

\theoremstyle{definition}

\theoremstyle{remark}

\DeclareMathOperator{\zfc}{\mathsf{ZFC}}

\newcommand{\bp}[1]{#1^{\omega}_{\Box}}
\newcommand{\boxprod}{\prod\nolimits^{\Box}}

\DeclareMathOperator{\cf}{cf}
\DeclareMathOperator{\cl}{cl}
\DeclareMathOperator{\pcf}{pcf}

\DeclareMathOperator{\pp}{pp}
\DeclareMathOperator{\Reg}{Reg}

\title{Countable box powers of Rudin spaces}
\date{\today}
\hypersetup{pdftitle={Countable box powers of Rudin spaces}}

\thanks{The author was supported by the United States--Israel Binational Science Foundation (BSF) under Grant No. 2023707}

\author[M. Kojman]{Menachem Kojman}
\address{Department of Mathematics, Ben-Gurion University of the Negev,
  P.O.B. 653, Be'er Sheva, 84105 Israel}
\urladdr{https://www.math.bgu.ac.il/~kojman/}
\date{\today}

\begin{document}
\begin{abstract}
Let $\mu<\delta$ be infinite cardinals with $\cf(\delta)=\omega$.
Answering a question of Rinot, we prove that the countable box power
of $X=X(\mu,\delta)$ is never homeomorphic to $X$ because
it contains a clopen copy of
the companion space $X'=X'(\mu,\delta)$. Each point of $X'\setminus X$
in this copy has local pseudocharacter $\delta$ in the box power, while
every point of $X$ has local pseudocharacter less than $\delta$.
 We also prove that
this power is never normal.
A clopen copy of $X\times X'$ exists inside the countable box power of $X$, 
in which the
diagonal of $X$ and a closed slice have no disjoint open neighborhoods.
\end{abstract}
\maketitle

\section{Introduction}
Fix an infinite cardinal $\mu$ and a sequence of regular cardinals
above $\mu$, $\overline \kappa=\langle \kappa_n\mid n<\omega\rangle$, whose range has no maximum. Denote $\delta=\sup \overline \kappa$.

Two spaces are constructed from those parameters:

\begin{equation*}
  X'(\mu,\overline \kappa)
    =\left\{t\in\prod_{n<\omega}(\kappa_n+1)
       \;\middle|\; (\forall n<\omega)\ \mu<\cf(t(n))\right\}
       \end{equation*}

       \begin{equation*}
       X(\mu,\overline \kappa)
    =\left\{x\in X'(\mu,\overline \kappa)\mid \sup\{\cf(x(n))\mid n<\omega\}<\delta\right\}.
\end{equation*}

Both spaces are topologized with the box product of the ordinal topologies.

When $\mu=\aleph_0$ and $\kappa_n=\aleph_{n+1}$, the space $X(\mu,\overline \kappa)$ is Rudin's famous Dowker space in $\zfc$ \cite{Rudin}. 
In \cite{Kojman} it was proved that whenever $\overline \kappa$ is 
strictly increasing and $\max \pcf A\le \kappa_n$ for every nonempty countable 
set of regular cardinals $A\subseteq (\mu,\kappa_n)$, the space 
$X(\mu,\overline \kappa)$ is a collectionwise normal  Dowker space.
It is consistent with $\zfc$ that this  condition holds  for all choices 
of $\mu$ and $\overline \kappa$,  and $\zfc$ implies that the class of pairs
$(\mu,\overline \kappa)$ for which it does hold is a proper class. 

In \cite{EKLM} it was shown that the homeomorphism type of the pair
of spaces
$(X',X)$ defined above depends only on $\mu$ and the supremum $\delta$,
which is a singular cardinal of cofinality $\omega$. This justifies 
the notation
\[X(\mu,\delta)\subseteq X'(\mu,\delta)\] 
for every pair of infinite cardinals $\mu<\delta>\cf(\delta)=\omega$.

We call every such $X(\mu,\delta)$ a \emph{Rudin space} and every such $X'(\mu,\delta)$ its companion space. Rudin's original $\zfc$ Dowker 
space is thus $X(\aleph_0,\aleph_\omega)$. Rudin proved 
that its companion space $X'(\aleph_0,\aleph_\omega)$ is 
ultraparacompact and Hart \cite{Hart} used this fact to 
prove that $X(\aleph_0,\aleph_\omega)$ is strongly collectionwise normal
and  proved also  that it is homeomorphic to its square.

Brodsky and Rinot asked for
 a proper class of 
Dowker spaces in ZFC that are homeomorphic to their squares. Eisworth,
Kojman, Lambie-Hanson, and Marun~\cite{EKLM} answered their question
by proving that $X(\mu,\delta)\cong (X(\mu,\delta))^n$ for every $n>0$,
thus in each of the proper class of cases in which $\zfc$ implies $X(\mu,\delta)$ is Dowker, it is an example of a Dowker space which is homeomorphic to its square. Another result from the same paper is that  $X'(\mu,\delta)$ is always ultraparacompact and homoeomorphic to   $(X'(\mu,\delta))^\omega$ with the  box topology.

In response to  this result, Rinot asked whether also
the countable box power of $X(\mu,\delta)$ is homeomorphic to $X(\mu,\delta)$. Part~\textup{(a)}
of the main theorem below answers Rinot's question in the negative for
every $\mu<\delta>\cf(\delta)=\omega$.

Before stating the main result let us 
mention that normality of Rudin spaces was completely characterized  in two different ways: by a pcf theoretic 
conditions and by purely topological ones~\cite{EK}. We quote the former here 
and the latter below. 

\begin{theorem}\label{normality}
  Let $\mu<\delta$ be infinite cardinals with
  $\cf(\delta)=\aleph_0$. Then the following conditions are equivalent:
  \begin{enumerate}
    \item $X(\mu,\delta)$ is normal;
    \item $\max\pcf A<\delta$ for every nonempty countable set
      $A\subseteq\Reg\cap(\mu,\delta)$ with $\sup A<\delta$;
    \item $\pp(\nu)<\delta$ for every cardinal
      $\nu\in(\mu,\delta)$ with $\cf(\nu)=\aleph_0$.
   
  \end{enumerate}
\end{theorem}

Here $\pp$ denotes Shelah's pseudopower operation (see ~\cite[Definition~1.4.2 and (1.4.7)]{E}).

Let us state now the main result. For a space $Z$, let $\bp{Z}$ denote the countable box power of $Z$.

\begin{theorem}\label{thm:main}
Let $\mu<\delta$ be infinite cardinals with $\cf(\delta)=\omega$,
and let $X=X(\mu,\delta)$.
\begin{enumerate}
\item[\textup{(a)}] $\bp{X}$ is not homeomorphic to $X$. In fact,
  $\bp{X}$ has a point of local pseudocharacter $\delta$, and every
  point of $X$ has local pseudocharacter strictly less than $\delta$.
\item[\textup{(b)}] $\bp{X}$ is not normal.
\end{enumerate}
\end{theorem}

When $X(\mu,\delta)$ is normal,   all positive finite powers of it 
are collectionwise normal and its
countable box power is nonnormal. When it is nonnormal, the proof of
Theorem~\ref{normality} produces in it
two  disjoint closed sets which cannot be separated, modeled after
the classic example, due independently to  Dieudonn\'e and Morse,
of the diagonal and the face inside the  product of ordinal spaces $(\omega_1+1)\times\omega_1$  (see Kelley's treatment of the ordinal
example~\cite[Chapter~4, Problem~E]{Ke}). Part~(b) of 
Theorem~\ref{thm:main} uses a similar construction inside the product
$X\times X'$, which embeds as a clopen subspace into $\bp{X}$.
 We discuss this similarity below. 

\section{A clopen copy of the companion space}

Fix $\mu,\delta$ as in Theorem~\ref{thm:main}, put $\rho=\mu^+$, and
choose a strictly increasing sequence $\langle\kappa_n:n<\omega\rangle$
of regular cardinals with $\rho<\kappa_0$ and supremum $\delta$.
The homeomorphism theorem for pairs in~\cite{EKLM} allows us to use
any such presentation. For $n<\omega$, give
\[
 Q_n=\{\xi\leq\kappa_n:\cf(\xi)>\mu\}
\]
the subspace topology inherited from the ordinal $\kappa_n+1$. In this
presentation the companion and its distinguished subspace are
\begin{align*}
 Y=X'(\mu,\delta)&=\boxprod_{n<\omega}Q_n,\\
 X=X(\mu,\delta)&=\bigl\{x\in Y:\sup_{n<\omega}\cf(x(n))<\delta\bigr\}.
\end{align*}
Here and below $<$ and $\leq$ are coordinatewise. For $h<y$, the sets
$(h,y]=\{z:h<z\leq y\}$, intersected with the space in question, form
a neighborhood base at $y$. The lower endpoint $h$ may be any function
below $y$. The top point $p=\langle\kappa_n:n<\omega\rangle$ belongs
to $Y\setminus X$.

\begin{proposition}\label{prop:embedding}
There is a clopen embedding $e:Y\longrightarrow\bp{X}$.
\end{proposition}

\begin{proof}
In the $n$th copy of $X$, let only the $n$th coordinate vary. More
precisely, for $\xi\in Q_n$ define
\[
 e_n(\xi)(k)=
 \begin{cases}
   \xi,&k=n,\\
   \rho,&k\ne n.
 \end{cases}
\]
Every coordinate of $e_n(\xi)$ has cofinality at most $\kappa_n<\delta$,
so $e_n(\xi)\in X$. Projection onto coordinate $n$ is the inverse of
the homeomorphism $e_n:Q_n\to S_n$, where
\[
 S_n=\{x\in X:x(k)=\rho\text{ for every }k\ne n\}.
\]
Indeed, a box cuts $S_n$ in an open set of its one variable
coordinate. Since $\rho$ is the least member of each $Q_k$, its
singleton is clopen in $Q_k$. Thus $S_n$ is open by the box topology,
and closed as an intersection of closed coordinate conditions.

Taking the box product of the maps $e_n$ gives the embedding
\[
   e(y)=\langle e_n(y(n)):n<\omega\rangle .
\]
Its range $\boxprod_{n<\omega}S_n$ is open. Its complement is the
union, over $n$, of the cylinders whose $n$th coordinate lies outside
$S_n$, so the range is also closed.
\end{proof}

The array $e(p)$ has $\kappa_n$ in position $(n,n)$ and $\rho$
elsewhere. The cofinalities in its $n$th row are bounded by
$\kappa_n$. Taken over all rows, these bounds have supremum $\delta$.

\section{Local pseudocharacter}

We denote by $\psi(z,Z)$ for the least infinite cardinal $\tau$ such that
$\{z\}$ is the intersection of at most $\tau$ open neighborhoods of $z$
in $Z$. Write $\psi(Z)=\sup_{z\in Z}\psi(z,Z)$. The symbols   $\chi(Z)$
and $t(Z)$ denote the character and tightness of $Z$, respectively.

We quote now  the cardinal-function characterization of  normality in 
Rudin spaces.

\begin{theorem}[Eisworth--Kojman, {\cite[Corollary~1.3]{EK}}]
Let $\mu<\delta$ be infinite cardinals with $\cf(\delta)=\omega$,
and put $X=X(\mu,\delta)$. The following are equivalent.
\begin{enumerate}
  \item[\textup{(i)}] $X$ is normal.
  \item[\textup{(ii)}] $\psi(X)=\chi(X)$.
  \item[\textup{(iii)}] $\psi(X)=t(X)$.
  \item[\textup{(iv)}] $\psi(X)=\chi(X)=t(X)=\delta$.
\end{enumerate}
\end{theorem}

In all Rudin spaces $X(\mu,\delta)$ it holds that  $\psi(X)=\delta$ and $\chi(X)=t(X)$. Indeed, when $X$
is nonnormal there is a point $x\in X$ with
$\psi(x,X)<\delta<\chi(x,X)=t(x,X)$~\cite[Remark~4.3]{EK}.

For Rinot's question the relevant issue is whether the supremum
$\delta$ of the local pseudocharacters is attained.

\begin{proposition}\label{prop:psi}
For every $x\in X$, $\psi(x,X)<\delta$. For every $y\in Y\setminus X$,
\[
       \psi(y,Y)=\psi(e(y),\bp{X})=\delta .
\]
\end{proposition}

\begin{proof}
For $y\in Y$ and $n<\omega$, choose a cofinal set $C_n\subseteq y(n)$
of size $\cf(y(n))$. The cylinders
\[
  \{z\in Y:\beta<z(n)\leq y(n)\},
       \qquad n<\omega,\quad \beta\in C_n ,
\]
have intersection $\{y\}$. Their number is at most
$\sum_{n<\omega}\cf(y(n))=\sup_{n<\omega}\cf(y(n))$.
This gives the upper bound $\delta$ in $Y$. For $y=x\in X$, their
traces on $X$ give a bound strictly below $\delta$. Note that
the upper bound may be strict. If $z\in X$ is the point for which
$z(n)=\mu^+$ for every $n$ then $z$ is an isolated point, and its 
pseudocharacter is therefore $1$, not $\mu^+$.

Now let $y\in Y\setminus X$ and let $\tau<\delta$ be an infinite
cardinal. Given neighborhoods $U_i$ of $y$ for $i<\tau$, choose
$(h_i,y]\cap Y\subseteq U_i$. There is a coordinate $n$ with
$\cf(y(n))>\max\{\tau,\rho\}$. Hence
$b=\sup_{i<\tau}h_i(n)<y(n)$ and $b+\rho<y(n)$, where the addition
is ordinal addition. Replacing $y(n)$ by $b+\rho$ produces a second
point of $\bigcap_{i<\tau}U_i$, since $\cf(b+\rho)=\rho$. This proves
the lower bound. Proposition~\ref{prop:embedding} identifies $Y$ with
an open subspace of $\bp{X}$, so local pseudocharacter at $e(y)$ is the
same as at $y$ in $Y$. Taking $y=p$ proves
Theorem~\ref{thm:main}\textup{(a)}.
\end{proof}

\begin{remark}
Both spaces have global pseudocharacter $\delta$. Indeed,
$e_n(\kappa_n)\in X$ has local pseudocharacter $\kappa_n$, since
the clopen subspace $S_n$ is a copy of $Q_n$ and the ordinals of
cofinality $\rho$ are cofinal in $\kappa_n$. In $\bp{X}$ every point
can be isolated by pulling back isolating families from its countably
many factors, using at most $\delta$ neighborhoods altogether.
Thus $\delta$ is the supremum of the local pseudocharacters in both
spaces, and is attained in the box power alone.
\end{remark}

\section{Nonnormality of $\bp{(X(\mu,\delta))}$}

Reserving one factor for $X$ and applying Proposition~\ref{prop:embedding}
in the remaining factors gives a clopen embedding
\[
   X\times Y\ \longrightarrow\ X\times\bp{X}\ \cong\ \bp{X},
   \qquad (x,y)\longmapsto (x,e(y)).
\]
The last homeomorphism just reindexes the factors. A box in the full
power is a product of an open set in the reserved factor and a box in
the remaining factors. We give first the extension argument for
nonnormality of $X\times Y$.

\begin{lemma}\label{lem:mixed}
Suppose $A$ is a proper dense subspace of a Hausdorff space $T$, and
$A^2$ is $C$-embedded in $T^2$. Then $A\times T$ is nonnormal.
\end{lemma}

\begin{proof}
Fix $t\in T\setminus A$. In $W=A\times T$ the sets
\[
 D=\{(a,a):a\in A\},\qquad F=A\times\{t\}
\]
are disjoint and closed. The first is the trace of the closed diagonal
of $T^2$. By density, $(t,t)$ belongs to the closures in $T^2$ of
both $D$ and $F$.

If $W$ were normal, Urysohn's lemma would give a continuous
$u:W\to[0,1]$ equal to $0$ on $D$ and $1$ on $F$. By $C$-embedding,
$u|_{A^2}$ has a continuous real-valued extension to $T^2$. On $W$
the extension agrees with $u$, since $A^2$ is dense in $W$. Its value
at $(t,t)$ must therefore be both $0$ and $1$.
\end{proof}

\begin{proof}[Proof of Theorem~\ref{thm:main}\textup{(b)}]
The square $X^2$ is $C$-embedded in $Y^2$ by the extension theorem
of~\cite{EKLM}. For Rudin's original space this is already done by Hart
in~\cite[p.~804, (vii)]{Hart}. To see that $X$ is dense in $Y$, take a
basic neighborhood $(h,y]\cap Y$. Retain $y(n)$ when
$\cf(y(n))=\rho$, and replace $y(n)$ by $h(n)+\rho$ otherwise.
The resulting point belongs to the neighborhood and has cofinality
$\rho$ in every coordinate. Since $p\notin X$, Lemma~\ref{lem:mixed}
applies. The clopen copy of $X\times Y$ in $\bp{X}$ now proves
\textup{(b)}, since every closed subspace of a normal space is normal.
\end{proof}

\needspace{10\baselineskip}
For the particular top point $p=\langle\kappa_n:n<\omega\rangle$, there
is also a direct proof which does not appeal to $C$-embeddability. 
It shows that the diagonal and the slice
already fail to have disjoint open neighborhoods.

\begin{proposition}\label{prop:diagonal}
In $X\times Y$ let $D=\{(x,x):x\in X\}$ and $F=X\times\{p\}$.
For every open set $V$ containing $F$ it holds that  $\cl(V)\cap D\ne\emptyset$.
\end{proposition}

\begin{proof}
For each $x\in X$ choose $h_x<p$ such that
$\{x\}\times((h_x,p]\cap Y)\subseteq V$. Recursively choose
$x_\alpha\in X$ for $\alpha<\rho$ so that $\cf(x_\alpha(n))=\rho$
for every $n$ and, whenever $\beta<\alpha<\rho$,
\[
       \max\{x_\beta(n),h_{x_\beta}(n)\}<x_\alpha(n)<\kappa_n
       \qquad(n<\omega).
\]
At each coordinate fewer than $\rho$ earlier pairs of ordinals have
been specified. Their supremum lies below the regular cardinal
$\kappa_n>\rho$, and adding $\rho$ to it gives a permissible next
entry.

Let $z(n)=\sup_{\alpha<\rho}x_\alpha(n)$. The sequence in each
coordinate is strictly increasing of regular length $\rho<\kappa_n$,
so $z(n)<\kappa_n$ and $\cf(z(n))=\rho$. Thus $z\in X$. Moreover, the sequence $\langle x_\alpha\mid \alpha<\rho\rangle$ converges to $z$ in the box topology. Indeed, for any $g<z$ and every
$n$ choose $\alpha_n<\rho$ with $g(n)<x_{\alpha_n}(n)$. The countably
many $\alpha_n$ have supremum below $\rho$, and from that stage onward
$x_\alpha\in(g,z]$ (this is the well-known "rectangle argument" from pcf 
theory).

For every $\alpha<\rho$ we have $h_{x_\alpha}<z\leq p$, hence
$(x_\alpha,z)\in V$. These pairs converge to $(z,z)\in D$.
\end{proof}

In $(\omega_1+1)\times\omega_1$, the diagonal and the edge
$\{\omega_1\}\times\omega_1$ are disjoint closed sets, and their
closures in $(\omega_1+1)^2$ meet at $(\omega_1,\omega_1)$.  In our mixed product $X\times Y$ the two
sets are literally the diagonal of $X$ and $X\times\{p\}$, with
common boundary point $(p,p)$ in $Y^2$.

In the necessity direction of the characterization of normality
\cite[Proposition~3.3]{EK} the diagonal comes from the pcf hypothesis. 
The assumption that $\pp(\nu)\ge \delta$ for some cardinal $\nu\in (\mu,\delta)$ give a \emph{pcf scale} below $\nu$
of length $\delta^+$; another pcf scale of the same length comes from the representation theorem for successors. These two scales combine to produce 
a sort of closed diagonal, roughly, for a diagonal vs. face argument.
The basic nonnormality mechanism, however, is quite similar to the one 
which is presented here. For more details see \cite{EK}.

\end{document}